\documentclass[11pt,reqno]{amsart}
\usepackage[letterpaper,hmargin=1.05in,vmargin=0.91in]{geometry}
\usepackage{amssymb,mathtools}
\allowdisplaybreaks[2]
\usepackage{microtype}
\usepackage[hidelinks]{hyperref}
\hypersetup{
  pdftitle={The Pauli Problem for Finitely Many Quadratures},
  pdfauthor={Xiang Fang and Shengzhao Hou},
  pdfsubject={Phase retrieval and pure-state quadrature tomography},
  pdfkeywords={Pauli problem, phase retrieval, quadratures, fractional Fourier transform, pure-state tomography, free Schrodinger evolution, Bargmann-Fock space}
}

\newtheorem{theorem}{Theorem}[section]
\newtheorem{proposition}[theorem]{Proposition}
\newtheorem{lemma}[theorem]{Lemma}
\newtheorem{corollary}[theorem]{Corollary}
\theoremstyle{remark}
\newtheorem{remark}[theorem]{Remark}
\numberwithin{equation}{section}

\newcommand{\R}{\mathbb R}
\newcommand{\C}{\mathbb C}
\newcommand{\calF}{\mathcal F}
\newcommand{\calB}{\mathcal B}
\newcommand{\norm}[1]{\lVert#1\rVert}
\newcommand{\abs}[1]{\lvert#1\rvert}
\newcommand{\ip}[2]{\langle #1,#2\rangle}
\newcommand{\proj}[1]{\lvert #1\rangle\langle #1\rvert}
\DeclareMathOperator{\Tr}{Tr}
\DeclareMathOperator{\dist}{dist}

\title[The Pauli problem for finitely many quadratures]
      {The Pauli Problem for Finitely Many Quadratures}
\author{Xiang Fang}
\address{National Yang Ming Chiao Tung University, Hsinchu, Taiwan (R.O.C.)}
\email{xfang@nycu.edu.tw}
\thanks{X. F. was supported by National Science and Technology Council
(No.~114-2115-M-A49-003-MY3).}
\author{Shengzhao Hou}
\address{School of Mathematical Sciences, Soochow University,
Suzhou 215006, P. R. China}
\email{shou@suda.edu.cn}
\thanks{S. H. was supported by National Natural Science Foundation of China
(No.~12371133).}
\date{November 30, 2026}

\begin{document}

\begin{abstract}
We show that no finite family of quadratures determines every pure state in
\(L^2(\R)\). A quadrature is a nonzero real linear combination of
position and momentum, measured through its complete probability
distribution. For every prescribed finite family, we construct
orthogonal unit vectors related by reflection with identical
quadrature laws, without any arithmetic restriction on the directions.
Equivalently, no finite family of fractional Fourier intensities
recovers every \(L^2\) function up to constant phase.
The proof establishes a quantitative simultaneous symmetrization
principle: the \(L^2\) distance to the set of unit vectors with even
measured densities is bounded by the sum of square roots of the
individual \(L^1\) reflection defects. An oscillatory correction
makes one density exactly even with arbitrarily small increases in
the other defects, and a summable iteration gives exact simultaneous
evenness. Since a countable dense family is known to suffice, the
least cardinality of a determining quadrature family is countably
infinite. The result also gives
orthogonal initial states with identical position densities at any
prescribed finite set of times for the one-dimensional free
Schr\"odinger equation.
\end{abstract}

\maketitle

\section{Introduction}
\label{sec:intro}

The Pauli problem asks whether a wave function is determined, up to
a constant phase, by its position and momentum probability densities.
For a normalized function \(f\in L^2(\R)\), these are
\(\abs f^2\) and \(\abs{\calF f}^2\), where \(\calF\) is the
unitary Fourier transform. Unit vectors that differ by a constant
factor of modulus one represent the same pure state. The classical
pair of densities does not determine every pure state; see
Corbett and Hurst~\cite{ch} for a classical mathematical treatment
of the problem and~\cite{gkr} for a survey of phase retrieval.

A natural extension measures other real linear combinations of
position and momentum. These observables are called
\emph{quadratures}. Their probability densities are squared moduli
of fractional Fourier transforms, after a rescaling of the outcome
variable. Thus quantum tomography and fractional Fourier phase retrieval lead
to the same question: can a fixed finite family of quadratures
determine every pure state? Unlike a finite collection of scalar
observations, each direction supplies a complete probability density
on the real line.

Jaming~\cite{jaming} studied this extension of the Pauli problem,
including uniqueness under additional assumptions on the signal.
In 2015, Carmeli, Heinosaari, Schultz, and Toigo~\cite{chst} proved
that every triple of quadratures fails to determine all pure states,
and left open whether four directions can suffice. They also proved
nonuniqueness for finite families with all angle differences rational
multiples of \(\pi\). Andreys and Jaming~\cite{aj} subsequently
established nonuniqueness for finite
families of arbitrary size whose angles have rational cotangents.
In this paper we resolve the question for general finite families: no finite family
suffices, and the indistinguishable states can be chosen orthogonal
and related by reflection.

\subsection{The main result}
Let \(Qh(x)=xh(x)\) and \(Ph(x)=-ih'(x)\). For real
\((a,b)\ne(0,0)\), denote by \(X_{a,b}\) the self-adjoint closure of
\(aQ+bP\) on the Schwartz class. For a unit vector \(h\in L^2(\R)\)
and a Borel set \(B\subset\R\), write
\[
 \mu_{a,b}^h(B)=\ip{h}{\mathbf1_B(X_{a,b})h}.
\]
The inner product is linear in its second entry. Let
\(Rh(x)=h(-x)\) be reflection.

\begin{theorem}\label{thm:main}
For every finite family of quadratures, there is a unit vector
\(f\in L^2(\R)\) such that
\[
 \ip{f}{Rf}=0,\qquad
 \mu_{a,b}^{f}=\mu_{a,b}^{Rf}
\]
for every quadrature \(X_{a,b}\) in the family. The equalities hold
as probability measures on the entire real line.
\end{theorem}

Since multiplying a quadrature by a nonzero real number only
rescales its outcome, it suffices to consider the rotated quadratures
\(Q\cos\theta+P\sin\theta\).

\subsection{Connections and consequences}
To see the connection with fractional Fourier transforms, use the convention
\(\calF_\theta h_n=e^{-in\theta}h_n\) on the normalized Hermite
basis. Then \(\calF_{\pi/2}=\calF\) and
\[
 \calF_\theta^*Q\calF_\theta=Q\cos\theta+P\sin\theta.
\]
The density of this quadrature is therefore
\(\abs{\calF_\theta f}^2\). Theorem~\ref{thm:main} says that no
finite set of fractional Fourier intensities determines every
\(L^2(\R)\) function up to constant phase; see~\cite{jaming} for
this formulation of the generalized Pauli problem.

In quantum tomography, determining a pure state means determining
the rank-one projection \(\proj f\). Thus no finite quadrature family
is informationally complete for pure states. A countable dense set
of directions determines even arbitrary density operators~\cite{klp}.
Together these results give the minimum determining cardinality
\(\aleph_0\) for pure states.

A further motivation comes from observing an evolving wave function.
For the one-dimensional free Schr\"odinger evolution,
\[
 U(t)=e^{-itP^2/2},\qquad U(t)^*QU(t)=Q+tP.
\]
Thus position densities at prescribed times are precisely the initial
quadrature densities in the corresponding directions. Jaming~\cite{jaming-schrodinger}
discussed phase retrieval for Schr\"odinger evolutions. In the
introduction to their September 2026 preprint, Pineau, Ramos, and
Taylor~\cite{prt} explicitly identify the minimum number of observation
times for universal recovery in the free evolution as an open question.
Theorem~\ref{thm:main} rules out every finite set of times in one space
dimension, with orthogonal initial states having identical observed
densities. In contrast, their Theorem~A gives uniqueness from densities
over an open time interval for two solutions with the same real
potential in a class containing zero. The distinction between finite and interval data
holds for the same unrestricted \(L^2\) state class in the free case.

The same obstruction has a phase-space formulation. For the
orthogonal pair in Theorem~\ref{thm:main}, the projection difference
\(T=\proj f-\proj{Rf}\) is a self-adjoint trace-zero operator of
rank two whose Weyl characteristic vanishes on the prescribed
lines through the origin. Conversely, such a nonzero operator
gives an indistinguishable orthogonal pair~\cite{chst}.
The Bargmann transform transfers this formulation to the Fock
space of entire functions square-integrable for a Gaussian
measure~\cite{folland}; the data there are spectral laws, not
pointwise moduli on complex lines. Section~\ref{sec:consequences}
gives the precise identities.

\subsection{Relation to previous results}
The distinction from earlier constructions is in the way interference
is controlled. For rational cotangents, Andreys and Jaming~\cite{aj},
extending a method of Janssen, use the Zak transform to construct
components with disjoint supports in all the measured representations.
They also study approximation of prescribed fractional Fourier
moduli on bounded observation intervals. Our argument instead uses
oscillations with small interference in \(L^1(\R)\), not exact support
separation. A summable correction procedure turns this global
approximation into exact equality of the complete quadrature laws.

The class of states and the class of measurements both matter.
Jaming obtained uniqueness results for restricted classes, including
pairs of finite Hermite expansions measured at suitably chosen
angles~\cite{jaming}. Such results are compatible with our
nonuniqueness theorem on the unrestricted space \(L^2(\R)\).
Conversely, Jaming and Rathmair~\cite{jr} constructed three coded
Fourier measurements, using bounded real masks, that determine
every \(L^2(\R)\) function up to constant phase. Thus the
obstruction here is specific to quadratures, not to finite
families of function-valued observations in general. In particular,
our theorem does not decide Wright's conjecture concerning the
addition of a general unitary measurement to position and momentum
measurements (see~\cite{jr}).

For arbitrary density operators, Kiukas and Schultz~\cite{ks}
showed that the determining directions must be dense (modulo
\(\pi\)). This does not settle the pure-state question: a nonzero
trace-class operator in the measurement kernel need not have rank
two. Theorem~\ref{thm:main} supplies the required difference of two
rank-one projections.

\subsection{Idea of the proof}
Reflection reverses the outcome of every quadrature, so we seek a
state whose measured densities are all even. The difficulty is that
correcting one density may disturb the others. Before normalization,
we raise the smaller of each pair of reflected density values to
the larger one. Adding a correction perpendicular to the original
spectral value in the complex plane accomplishes this exactly,
leaving the sign of the correction free.
We exploit this freedom by choosing a rapidly oscillating sign.
Large modulations separate the Fourier components asymptotically,
while opposite quadratic oscillations make their leading density
profiles reflections of one another. Thus the other asymmetries can
increase by arbitrarily little in \(L^1\), and the \(L^2\) cost of
the repair is bounded by the square root of the selected defect.
This is the content of Proposition~\ref{prop:repair}.

The correction principle gives a quantitative result for arbitrary
unit vectors. Write \(\rho_s(h)\) for the density in a quadrature
direction \(s\), and let
\[
 \Delta_s(h)=\norm{\rho_s(h)-R\rho_s(h)}_1,
 \qquad
 \mathcal E_S=\{h:\norm h_2=1,\ \Delta_s(h)=0\ (s\in S)\},
\]
where \(S\) is any nonempty finite set of distinct directions.
Theorem~\ref{prop:iterate} proves the global error bound
\[
 \dist_{L^2}(h,\mathcal E_S)
 \le \sum_{s\in S}\sqrt{\Delta_s(h)/2}
 \qquad(\norm h_2=1).
\]
The bound does not involve the angular separation of the directions,
although the oscillation parameters used to construct the correction
depend on the state and the prescribed family. The estimate permits
us to turn nearly even measured densities into exactly even ones
without a large change in the underlying vector.

To obtain a pair of distinct states, we start with a vector
orthogonal to its reflection and with nearly even measured densities.
Repeated repairs with geometrically decreasing tolerances give a
limit with all measured densities even. The summable \(L^2\) costs
ensure that both parity components remain nonzero when the initial
defects are sufficiently small. Their measured
real cross terms vanish, so separate normalization gives the desired
orthogonal pair. The same theorem shows that either normalized parity
component can approximate a prescribed unit vector of the corresponding
parity (Corollary~\ref{cor:parity-density}). The construction provides
no control of the partners' oscillator energy.

Section~\ref{sec:prelim} records the spectral and oscillatory
identities used in the repair. The main arguments are in
Sections~\ref{sec:repair} and~\ref{sec:iteration}; the consequences and
regularity discussion follow in Section~\ref{sec:consequences}.
Appendix~\ref{app:parameters} quantifies the parameter choices.

\section{Quadrature representations and quadratic oscillation}
\label{sec:prelim}

To compare the effects of a correction in different quadrature
representations, we use the Fourier transform and quadratic phase
multipliers. These are standard tools in fractional Fourier analysis
and metaplectic theory (see~\cite{aj} and~\cite[Chapter~4]{folland}).

We use the Fourier convention
\[
 (\calF h)(\xi)=(2\pi)^{-1/2}
          \int_{\R}h(x)e^{-ix\xi}\,dx
\]
on the Schwartz class, extended unitarily to \(L^2(\R)\), and write
\(C_s h(x)=e^{isx^2/2}h(x)\). Up to rescaling the outcome, the
quadratures are parametrized by \(\R\cup\{\infty\}\):
\[
 X_s=P+sQ,\quad V_s=\calF C_s\quad(s\in\R),
 \qquad X_\infty=Q,\quad V_\infty=I.
\]
On the Schwartz class, differentiation gives \(X_s=C_s^*PC_s\)
for finite \(s\). Since \(\calF P\calF^*=Q\) and both \(C_s\) and
\(\calF\) preserve this class, \(V_s^* QV_s\) is the indicated
self-adjoint closure. Here \(X_{a,b}=bX_{a/b}\) if \(b\ne0\), and
\(X_{a,0}=aQ\).
For \(h\in L^2(\R)\), write \(\rho_s(h)=\abs{V_s h}^2\), the density
of the law for unit \(h\). Since \(\calF\) and \(C_s\) commute with
reflection, \(\rho_s(Rh)=R\rho_s(h)\), where \(R\) also acts on
densities. Thus evenness of the density is equivalent to equality
of the measured laws of a state and its reflection.

For \(h,k\in L^2(\R)\), Cauchy--Schwarz gives
\begin{equation}\label{eq:density}
 \norm{\rho_s(h)-\rho_s(k)}_1
 \le(\norm{h}_2+\norm{k}_2)\norm{h-k}_2 .
\end{equation}
This estimate applies after any common unitary transformation:
\(L^2\) norm convergence gives \(L^1\) density convergence.

We recall the usual Fresnel identity in our normalization. Its
density limit applies to arbitrary \(L^2\) amplitudes; the signed
rescaling reflects the profile when \(t<0\).

\begin{lemma}[Fresnel scaling]\label{lem:fresnel}
For \(A\in L^2(\R)\) and \(t\ne0\), the following identity holds in
\(L^2(\R,dy)\):
\begin{equation}\label{eq:fresnel}
 \sqrt{\abs t}\,e^{ity^2/2}(\calF C_t A)(ty)=
 e^{i\pi\operatorname{sgn}(t)/4}
  \calF^{-1}\bigl(e^{-i\xi^2/(2t)}(\calF A)(\xi)\bigr)(y).
\end{equation}
In particular, as \(\abs t\to\infty\),
\begin{equation}\label{eq:densfresnel}
 \left\|\abs{\calF C_t A}^2-
       \frac{1}{\abs t}\abs{A(\cdot/t)}^2\right\|_1\longrightarrow0 .
\end{equation}
\end{lemma}

\begin{proof}
For Schwartz \(A\), completing the square on the left of
\eqref{eq:fresnel} gives convolution by
\(K_t(y)=(|t|/(2\pi))^{1/2}e^{ity^2/2}\).
Regularizing by \(e^{-\epsilon y^2/2}\), \(\epsilon>0\), gives the
convolution multiplier
\[
 \frac{\sqrt{|t|}}{\sqrt{\epsilon-it}}\,
       \exp\!\left(-\frac{\xi^2}{2(\epsilon-it)}\right).
\]
Here the square root has positive real part. The multipliers are
bounded by \(1\) in modulus and converge pointwise to
\(e^{i\pi\operatorname{sgn}(t)/4}e^{-i\xi^2/(2t)}\).
The regularized convolutions converge in \(L^2\) by Plancherel
and dominated convergence, and pointwise to \(K_t*A\) since \(A\)
is integrable. This gives \eqref{eq:fresnel} on the Schwartz class;
unitarity of both sides extends it to all \(A\in L^2(\R)\).

By Plancherel and dominated convergence, the right-hand side of
\eqref{eq:fresnel}, after removal of the constant phase, tends to
\(A\) in \(L^2\) as \(\abs t\to\infty\).
Apply \eqref{eq:density} and change variables with Jacobian
\(\abs t\) to obtain \eqref{eq:densfresnel}.
\end{proof}

The following standard change-of-direction formula reduces the
estimates in the next section to operators \(\calF C_b\) (for the
symplectic background, see~\cite[Chapter~4]{folland} and
\cite[Section~3]{chst}).

\begin{lemma}[Change of direction]\label{lem:change}
If \(j\ne k\) are quadrature directions, then \(V_kV_j^*\) is
\(\calF C_b\) followed by a unitary dilation
\(D_\lambda u(y)=|\lambda|^{1/2}u(\lambda y)\), \(\lambda\ne0\),
and an output factor of modulus one, for some \(b\in\R\).
Consequently the
\(L^1\) norm of the antisymmetric part of the output density is
the same as for \(\calF C_b\). The same assertion holds for the
antisymmetric part of the difference of two output densities.
\end{lemma}

\begin{proof}
If \(j=\infty\), take \(b=k\) and \(\lambda=1\). If \(k=\infty\),
use \(V_j^*=C_{-j}\calF^*\) and \(\calF^*H=(\calF H)(-\cdot)\)
to obtain \(b=0\) and \(\lambda=-1\).
For finite \(j,k\), set \(d=k-j\ne0\). Then
\(V_kV_j^*=\calF C_d\calF^*\). Apply \eqref{eq:fresnel} to
\(A=\calF^*H\) with \(t=d\), and use
\(\calF^{-1}u=(\calF u)(-\cdot)\) to obtain
\[
 (\calF C_d\calF^* H)(y)
  =e^{i\pi\operatorname{sgn}(d)/4}|d|^{-1/2}e^{-iy^2/(2d)}
             (\calF C_{-1/d}H)(-y/d).
\]
Thus \(b=\lambda=-1/d\). The output phase drops out of the density.
The dilation sends \(\rho\) to \(\abs\lambda\rho(\lambda\,\cdot)\),
a linear \(L^1\)-isometry commuting with reflection. This gives both
asserted equalities of norms.
\end{proof}

\section{Exact symmetrization in one direction}
\label{sec:repair}

For a unit vector \(h\), we measure the asymmetry of its density in a
direction \(s\) by its \(L^1\) distance from the reflected density. We
call this the reflection defect and write
\[
 \Delta_s(h)=\norm{(I-R)\rho_s(h)}_1 .
\]
For unit vectors \(h,k\), estimate \eqref{eq:density} implies
\begin{equation}\label{eq:defect-continuity}
 \bigl|\Delta_s(h)-\Delta_s(k)\bigr|
 \le4\norm{h-k}_2.
\end{equation}
The next proposition makes a selected density exactly even at a cost
controlled by its defect, while allowing an arbitrarily small increase
in the other defects.

\begin{proposition}[Exact repair with simultaneous defect control]\label{prop:repair}
Let \(S\) be a finite set of distinct quadrature directions and
\(j\in S\). For any unit \(h\in L^2(\R)\) and any \(\varepsilon>0\),
there is a unit \(h'\in L^2(\R)\) satisfying
\begin{align}
 \Delta_j(h')&=0, &
 \norm{h'-h}_2^2&\le \tfrac12\Delta_j(h), \label{eq:repair1}\\
 \Delta_k(h')&\le
 \frac{\Delta_k(h)}{1+\Delta_j(h)/2}+\varepsilon
 \qquad(k\in S\setminus\{j\}). \label{eq:repair2}
\end{align}
\end{proposition}

\begin{proof}
We first choose the magnitude and phase of a correction to make the
\(j\)-density even. Its sign will remain free, and we will use that
freedom to control the other reflection defects. In the
\(j\)-representation, we raise the smaller of each pair of reflected
density values to the larger one. Set
\[
 F=V_jh,\qquad
 H(x)=\max\{\abs{F(x)},\abs{F(-x)}\},\qquad
 c=\int_{\R}(H^2-\abs F^2)=\tfrac12\Delta_j(h).
\]
Here \(H\) is even. The last equality follows because
\(\abs{F(-x)}^2-\abs{F(x)}^2\) has integral zero.
Also \(0\le c\le1\), since \(\Delta_j(h)\le2\).
If \(c=0\), take \(h'=h\). Suppose henceforth that \(c>0\).
Choose a measurable function \(a\) with
\(\abs a=(H^2-\abs F^2)^{1/2}\) and the phase of \(F\) wherever
\(F\ne0\), using phase \(1\) where \(F=0\).
Then \(\norm a_2^2=c\) and \(\overline F a\) is real a.e. Thus a
correction of the form \(ia\) times a real sign has no cross term
with \(F\) in the squared modulus.

We choose the sign from the square wave
\(\sigma(\theta)=\operatorname{sgn}(\cos\theta)\), assigning
value \(1\) at the zeros modulo \(2\pi\). It is real, even,
\(2\pi\)-periodic, of modulus one and mean zero. Evenness and zero mean will be useful in the Fourier expansion.
For \(n\in\mathbb N\) and a real offset \(\tau\), put
\[
 \phi_n(x)=n^2x+\tfrac12nx^2,\qquad
 G_{n,\tau}(x)=F(x)+ia(x)\sigma(\phi_n(x)+\tau).
\]
For every \(n,\tau\), the cross term vanishes and one has
\(\abs{G_{n,\tau}}^2=\abs F^2+\abs a^2=H^2\) a.e.
Thus \(h'=V_j^*G_{n,\tau}/\sqrt{1+c}\) is unit and has
an even \(j\)-density. Also \(\operatorname{Re}\ip{F}{G_{n,\tau}}=1\).
It follows that
\[
 \norm{h'-h}_2^2=2-\frac{2}{\sqrt{1+c}}\le c.
\]
It remains to choose \(n,\tau\) for \eqref{eq:repair2}.
By Lemma~\ref{lem:change}, we need only study the change in the
antisymmetric part of the density after applying \(\calF C_b\),
for finitely many fixed values of \(b\).

\smallskip
\noindent\emph{Finite Fourier sums.}
For estimation, we first replace the square wave by a finite Fourier
sum. We will show that opposite modes have nearly reflected densities
and that the interference tends to zero.
Let \(p\) be an even real trigonometric polynomial of mean zero,
with \(\sup|p|\le1\), and write
\(p(\theta)=\sum_{0<|\ell|\le K}c_\ell e^{i\ell\theta}\).
The zero mean ensures that no unshifted mode is added. For a fixed
\(b\), the image of
\(G^p_{n,\tau}=F+ia\,p(\phi_n+\tau)\) under \(\calF C_b\) is the
sum of the fixed vector \(B=\calF C_b F\) and the terms
\(i c_\ell e^{i\ell\tau}M_{n,\ell}\), where
\[
 M_{n,\ell}(\xi)=
 \bigl(\calF C_{\ell n}C_b a\bigr)(\xi-\ell n^2).
\]
The linear term in \(\phi_n\) shifts the \(\ell\)-th component by
\(\ell n^2\). The quadratic term determines the scale and shape of
its density profile, as we now see from Fresnel scaling. For every fixed nonzero
\(\ell\), \eqref{eq:densfresnel} gives
\begin{equation}\label{eq:packets}
 \norm{\abs{M_{n,\ell}}^2-P_{n,\ell}}_1\longrightarrow0,\qquad
 P_{n,\ell}(\xi)=\frac{1}{|\ell|n}
     \left|a\left(\frac{\xi-\ell n^2}{\ell n}\right)\right|^2 .
\end{equation}
Here the amplitude in Lemma~\ref{lem:fresnel} is the fixed
vector \(C_ba\), whose modulus is \(|a|\), and the large parameter
is the signed number \(\ell n\). In particular,
\begin{equation}\label{eq:profile-reflection}
 P_{n,-\ell}(\xi)=P_{n,\ell}(-\xi).
\end{equation}
This identity holds without any symmetry assumption on \(|a|\):
the sign in the denominator reflects the whole density profile,
not just its center.

The centers are separated on the scale \(n^2\), while the profiles
in \eqref{eq:packets} are dilated by factors \(|\ell|n\).
Intervals of radius \(n^{3/2}\) about the centers are therefore
disjoint for large \(n\). The squared norm of \(M_{n,\ell}\) outside
\(\{\abs{\xi-\ell n^2}<n^{3/2}\}\) tends to zero by
\eqref{eq:packets}, since the corresponding interval in the argument
of \(a\) has radius \(n^{1/2}/|\ell|\). The squared norm of \(B\)
outside \(\{\abs\xi<n^{3/2}\}\) also tends to zero.
To see why the interference is small, consider two different terms
\(u,v\) and let \(I_u\) be the interval associated with \(u\).
By Cauchy--Schwarz,
\[
 \norm{uv}_1\le
 \norm{u}_2\norm{\mathbf 1_{I_u}v}_2+
 \norm{\mathbf 1_{\R\setminus I_u}u}_2\norm{v}_2 .
\]
The first term tends to zero because \(I_u\) is disjoint from the
interval for \(v\); the second tends to zero by the tail estimate
for \(u\). Expanding the squared modulus and applying
\eqref{eq:packets} therefore gives
\begin{equation}\label{eq:split}
 \abs{\calF C_b G^p_{n,\tau}}^2
 =\abs{\calF C_b F}^2+
       \sum_{0<|\ell|\le K}|c_\ell|^2P_{n,\ell}+o_{L^1}(1),
\end{equation}
uniformly in \(\tau\), since the offset enters each mode only
through a constant factor of modulus one. By
\eqref{eq:profile-reflection} and \(|c_\ell|=|c_{-\ell}|\), the sum
on the right is even. Thus the change in the antisymmetric part of
the density tends to zero, even though the correction itself need
not tend to zero in norm. It follows that
\begin{equation}\label{eq:finiteanti}
 \sup_{\tau\in\R}
 \left\|(I-R)\bigl(
    \abs{\calF C_b G^p_{n,\tau}}^2-\abs{\calF C_b F}^2\bigr)\right\|_1
 \longrightarrow0 .
\end{equation}

\smallskip
\noindent\emph{Passage to the square wave.}
Exact evenness in the selected direction uses the square wave itself.
On \(\mathbb T=\R/(2\pi\mathbb Z)\) we use normalized Haar measure.
Approximation in \(L^2(\mathbb T)\) alone does not give the weighted
error after composition with \(\phi_n\); we obtain it by averaging
over the offset. Take \(p\) to be a Fej\'er mean of \(\sigma\).
These polynomials have the symmetry and bound above and approximate
\(\sigma\) in \(L^2(\mathbb T,d\theta/(2\pi))\). For every \(n\), Fubini's theorem
and translation invariance on the circle give
\begin{align}
 \int_0^{2\pi}\norm{G_{n,\tau}-G^p_{n,\tau}}_2^2\,\frac{d\tau}{2\pi}
 &=\int_{\R}|a(x)|^2\int_0^{2\pi}
    |(\sigma-p)(\phi_n(x)+\tau)|^2\,\frac{d\tau}{2\pi}\,dx \notag\\
 &=c\,\norm{\sigma-p}_{L^2(\mathbb T,d\theta/(2\pi))}^2 .
 \label{eq:offset}
\end{align}
For each fixed \(n\), one can therefore select an offset such
that
\[
 \norm{G_{n,\tau}-G^p_{n,\tau}}_2
 \le\sqrt{2c}\,\norm{\sigma-p}_{L^2(\mathbb T)}.
\]
If the average in \eqref{eq:offset} is zero, the error is zero for
almost every offset. This single input estimate holds after
every unitary change of representation, so the same offset
works for all the directions.

Since \(p\) is real and \(|p|\le1\), the cross term in
\(|F+iap|^2\) vanishes and
\(\norm{G_{n,\tau}}_2,\norm{G^p_{n,\tau}}_2\le\sqrt{1+c}\).
By \eqref{eq:density} and \(\norm{I-R}_{L^1\to L^1}\le2\),
the resulting error in the antisymmetric part of any output
density is at most
\begin{equation}\label{eq:offset-density-error}
 4\sqrt{2c(1+c)}\,\norm{\sigma-p}_{L^2(\mathbb T)}
 \le8\norm{\sigma-p}_{L^2(\mathbb T)}.
\end{equation}

We can now make the parameter choices in order, using
Lemma~\ref{lem:change} for each \(k\ne j\). First choose the Fej\'er polynomial \(p\)
so that \(\norm{\sigma-p}_{L^2(\mathbb T)}<\varepsilon/16\).
Keeping \(p\) fixed, choose one sufficiently large \(n\) such
that the left-hand side of \eqref{eq:finiteanti} is less than \(\varepsilon/2\) in all
the finitely many other representations. That estimate is
uniform in \(\tau\). Finally, choose one offset using
\eqref{eq:offset}. If \(S=\{j\}\), the conditions on the other
representations are empty.

The unnormalized \(k\)-density now has antisymmetric part of
norm at most \(\Delta_k(h)+\varepsilon\). Normalization divides
every output density by \(1+c\). Hence
\[
 \Delta_k(h')\le\frac{\Delta_k(h)+\varepsilon}{1+c}
 \le\frac{\Delta_k(h)}{1+c}+\varepsilon.
\]
This proves \eqref{eq:repair2} and completes the construction of
\(h'\).
\end{proof}

\section{Simultaneous symmetrization and orthogonal partners}
\label{sec:iteration}

Proposition~\ref{prop:repair} corrects one direction at a time.
To enforce all constraints, we cycle through the directions with
decreasing tolerances and control the total norm change.

Let \(S\) be a nonempty finite set of directions, \(m=|S|\), and
write
\[
 \mathcal E_S=\{h\in L^2(\R):\norm h_2=1,\
                       \Delta_s(h)=0\text{ for every }s\in S\}.
\]
This is a closed subset of \(L^2(\R)\) by \eqref{eq:density}.
The following theorem gives both the cost of the repeated repairs
and a sharper distance estimate in terms of the individual defects.

\begin{theorem}[Quantitative simultaneous symmetrization]\label{prop:iterate}
Let \(h\) be unit and let \(r>0\) satisfy
\(\max_{s\in S}\Delta_s(h)\le r\).
There is a vector \(h_*\in\mathcal E_S\) such that
\[
 \norm{h_*-h}_2\le 2m\sqrt r .
\]
In addition, for every unit \(h\),
\begin{equation}\label{eq:dist}
 \dist_{L^2}(h,\mathcal E_S)
   \le\sum_{s\in S}\sqrt{\Delta_s(h)/2}.
\end{equation}
\end{theorem}

\begin{proof}
Choose a fixed order for the directions and call one complete pass
through them a sweep. Since \eqref{eq:repair1} bounds the squared
\(L^2\) change, we choose tolerances whose square roots are summable.
Put \(r_\nu=4^{-\nu}r\) for \(\nu\ge0\).
During sweep \(\nu\ge1\) apply Proposition~\ref{prop:repair}
once to each direction, using \(\varepsilon=r_\nu/m\).
By \eqref{eq:repair1}, a defect is set to zero at its own step,
and by \eqref{eq:repair2} it can increase by at most \(r_\nu/m\)
at each later step. Thus at the end of the sweep each defect is
at most \(r_\nu\). Together with the initial hypothesis, this
shows that all defects at the start of sweep \(\nu\) are at most
\(r_{\nu-1}\).
Before a direction is corrected in that sweep, its defect may have
increased by at most \(r_\nu\). By \eqref{eq:repair1}, the \(L^2\)
change in each step is therefore at most
\(\sqrt{(r_{\nu-1}+r_\nu)/2}\le\sqrt{r_{\nu-1}}\).
The total cost is bounded by
\[
 m\sum_{\nu\ge1}\sqrt{r_{\nu-1}}=2m\sqrt r.
\]
All individual increments are summable, so the full sequence is
Cauchy in \(L^2\) and has a unit limit \(h_*\). At the sweep endpoints all defects
tend to zero, and \eqref{eq:defect-continuity} gives
\(h_*\in\mathcal E_S\). If \(h^{(\nu)}\) denotes the vector at
the end of sweep \(\nu\), summing the costs of the remaining sweeps gives
\begin{equation}\label{eq:sweep-tail}
 \norm{h^{(\nu)}-h_*}_2\le2m\sqrt{r_\nu},
 \qquad
 \max_{s\in S}\Delta_s(h^{(\nu)})\le r_\nu.
\end{equation}

To prove \eqref{eq:dist}, we retain the individual sizes of the
initial defects rather than bounding them all by their maximum.
For any \(\eta>0\), first perform one sweep with
\(\varepsilon=\eta/m\) per step. When direction \(s\) is handled
for the first time its defect is at most \(\Delta_s(h)+\eta\).
Thus this sweep costs at most
\(\sum_{s\in S}\sqrt{(\Delta_s(h)+\eta)/2}\) and leaves all
defects at most \(\eta\). The preceding part completes the process
at cost at most \(2m\sqrt{\eta}\). Their sum bounds the distance to \(\mathcal E_S\) for each \(\eta\).
Letting \(\eta\downarrow0\) proves \eqref{eq:dist}. The comparison
vector may depend on \(\eta\); no attainment of the infimum is needed.
\end{proof}

An even or odd unit vector belongs to \(\mathcal E_S\), but its
reflection represents the same pure state. We therefore seek a vector
orthogonal to its reflection with defects small enough to allow the
iteration to keep both its even and odd parts nonzero.

\begin{lemma}\label{lem:initial}
For every \(\delta>0\) there exists a unit vector \(h\) with
\(\ip{h}{Rh}=0\) and \(\max_{s\in S}\Delta_s(h)<\delta\).
\end{lemma}
\nopagebreak[4]
\begin{proof}
We use both translation and modulation to separate the reflected
components in all the prescribed representations.
Take an even compactly supported unit vector \(u\). Choose
\(\beta\in\R\) with \(\beta+s\ne0\) for every finite \(s\in S\);
only finitely many values of \(\beta\) are excluded.
For positive integers \(N\) let \(u_N(x)=e^{i\beta Nx}u(x-N)\).
The two position supports of \(u_N\) and \(Ru_N\) are disjoint
when \(N\) is large. For such \(N\), the vectors
\[
 h_N=\frac{u_N+iRu_N}{\sqrt2},\qquad
 Rh_N=\frac{Ru_N+iu_N}{\sqrt2}
\]
have norm one, and the relative phase gives
\(\ip{h_N}{Rh_N}=(i-i)/2=0\).
For finite \(s\), substitution in the Fourier integral for
\(\calF C_s u_N\) shows
\[
 |V_s u_N(\xi)|=|V_s u(\xi-N(\beta+s))|.
\]
For \(s=\infty\) the shift is \(N\). Our choice of \(\beta\)
ensures that the absolute value of the shift tends to infinity in
every direction. Because \(V_s u\) is even and \(V_s\) commutes
with reflection, the modulus of \(V_sRu_N\) is the opposite
translate of \(|V_su|\). For \(a\in L^2(\R)\) and \(|t|\to\infty\),
\(\int |a(x-t)a(x+t)|\,dx\to0\) by approximating \(a\)
in \(L^2\) by a compactly supported function and using
Cauchy--Schwarz. Only the interference between the translates survives in the
difference of the two densities. Thus
\[
 \Delta_s(h_N)\le 2\int_{\R}\abs{V_su_N}\,\abs{V_sRu_N}\longrightarrow0.
\]
This yields the stated \(h\), since \(S\) is finite.
\end{proof}

\begin{proof}[Proof of Theorem~\ref{thm:main}]
Discard repeated or proportional quadratures and express the
remaining directions by \(S\). The empty family is immediate,
so suppose \(m=|S|\ge1\).
The iteration need not preserve orthogonality to the reflection:
it suffices to keep the total change small.
Take \(r=(16m)^{-2}\) and choose \(h_0\) by
Lemma~\ref{lem:initial} with all defects below \(r\).
Theorem~\ref{prop:iterate} gives \(h_*\in\mathcal E_S\)
with \(\norm{h_*-h_0}_2\le1/8\).
As \(\ip{h_0}{Rh_0}=0\) and both vectors have norm one,
\[
 |\ip{h_*}{Rh_*}|
 \le 2\norm{h_*-h_0}_2\le \tfrac14 .
\]
The number \(q=\ip{h_*}{Rh_*}\) is real because \(R\) is
self-adjoint. The orthogonal even and odd parts
\(e=(h_*+Rh_*)/2\) and \(o=(h_*-Rh_*)/2\) therefore satisfy
\begin{equation}\label{eq:parity-margin}
 \norm e_2^2=\frac{1+q}{2},\qquad
 \norm o_2^2=\frac{1-q}{2},\qquad
 \frac38\le\norm e_2^2,\norm o_2^2\le\frac58.
\end{equation}
Both components are nonzero. To see why equalizing their norms
preserves the measured equalities, write
\(\rho_s(h_*)=\rho_s(Rh_*)\) as
\[
 |V_s e+V_s o|^2=|V_s e-V_s o|^2\qquad\text{a.e.}
\]
It implies \(\operatorname{Re}(\overline{V_s e}\,V_s o)=0\) for
each \(s\in S\). Multiplying \(e\) and \(o\) by positive real
constants only multiplies this real cross term by their product.
Thus the relation is preserved by separately normalizing \(e,o\)
to unit vectors \(e_0,o_0\). The vectors
\begin{equation}\label{eq:pair}
 f=\frac{e_0+o_0}{\sqrt2},\qquad
 g=\frac{e_0-o_0}{\sqrt2}=Rf
\end{equation}
have norm one and are orthogonal, since \(e_0,o_0\) are orthogonal
and have equal norms. The vanishing real cross term gives equal
densities in every direction in \(S\). Rescaling the outcome of each
original quadrature proves the theorem.
\end{proof}

At the end of each sweep, the same normalization yields exactly
orthogonal pairs with approximate agreement of the measured densities.
The following bounds quantify this agreement and the norm convergence.

\begin{proposition}[Approximation by orthogonal pairs]\label{prop:finite-stage}
Use the initialization and iteration in the proof of
Theorem~\ref{thm:main}. At each sweep endpoint \(h^{(\nu)}\), normalize
its even and odd parts and form \(f_\nu,g_\nu=Rf_\nu\) as in
\eqref{eq:pair}. These are orthogonal unit vectors and satisfy
\begin{align}
 \norm{\rho_s(f_\nu)-\rho_s(g_\nu)}_1
   &\le \frac4{\sqrt{15}}\,r_\nu
       &&(s\in S),\label{eq:finite-density}\\
 \norm{f_\nu-f}_2,\ \norm{g_\nu-g}_2
   &\le\frac{4m}{\sqrt3}\sqrt{r_\nu}.
       \label{eq:finite-norm}
\end{align}
\end{proposition}
\begin{proof}
Every partial iterate remains within \(1/8\) of \(h_0\), since the
sum of all increments is at most \(1/8\). Hence
\(q_\nu=\ip{h^{(\nu)}}{Rh^{(\nu)}}\) satisfies \(|q_\nu|\le1/4\),
and the squared norms of the even and odd parts obey
\eqref{eq:parity-margin}. Write these parts as \(e_\nu,o_\nu\).
Their positive norms satisfy
\(2\norm{e_\nu}_2\norm{o_\nu}_2=\sqrt{1-q_\nu^2}\).
Only the real cross term contributes to the difference of measured
densities. Forming the unit pair multiplies this difference by
\(1/(2\norm{e_\nu}_2\norm{o_\nu}_2)\). Hence
\[
 \Delta_s(f_\nu)=
 \frac{\Delta_s(h^{(\nu)})}{\sqrt{1-q_\nu^2}}.
\]
The denominator is at least \(\sqrt{15}/4\), and the defect at the
end of sweep \(\nu\) is at most \(r_\nu\) by \eqref{eq:sweep-tail}.
This proves \eqref{eq:finite-density}. To control normalization in
the norm estimate, we use the following identity for nonzero
Hilbert-space vectors \(x,y\), with \(a=\norm x\), \(b=\norm y\):
\[
 \norm{x-y}^2=(a-b)^2+
 ab\left\|\frac{x}{a}-\frac{y}{b}\right\|^2.
\]
Apply this identity to the corresponding parity components at the
sweep endpoint and at the limit. Their norms are all at least \(\sqrt{3/8}\), so each
normalized difference is bounded by \(\sqrt{8/3}\) times the original
difference. Orthogonality of the parity subspaces then gives
\[
 \norm{f_\nu-f}_2
 \le\frac2{\sqrt3}\norm{h^{(\nu)}-h_*}_2.
\]
Now \eqref{eq:sweep-tail} gives \eqref{eq:finite-norm}; reflection
is unitary.
\end{proof}

Theorem~\ref{prop:iterate} also gives information about the range
of possible parity components of the indistinguishable pairs. In
fact, one component can approximate a prescribed vector if the
other is allowed to vary.

\begin{corollary}[Density of admissible parity components]\label{cor:parity-density}
Let \(S\) be a nonempty finite set of quadrature directions and put
\(\mathcal H_\pm=\{v\in L^2(\R):Rv=\pm v\}\).
For every unit vector \(v\) in either parity subspace and every
\(\eta>0\), there are unit vectors \(e_0\in\mathcal H_+\) and
\(o_0\in\mathcal H_-\) satisfying
\[
 \operatorname{Re}(\overline{V_s e_0}\,V_s o_0)=0
 \quad\text{a.e.},\qquad s\in S,
\]
such that \(\norm{e_0-v}_2<\eta\) if \(v\in\mathcal H_+\), and
\(\norm{o_0-v}_2<\eta\) if \(v\in\mathcal H_-\).
Consequently the orthogonal reflection pair in \eqref{eq:pair}
can be chosen with the indicated normalized parity component
arbitrarily close to \(v\).
\end{corollary}

\begin{proof}
Write \(Rv=\epsilon v\), where \(\epsilon\in\{1,-1\}\), and use
\(u_N\) from the proof of Lemma~\ref{lem:initial}. For large \(N\),
\[
 w_N=\frac{u_N-\epsilon Ru_N}{\sqrt2}
\]
is a unit vector of parity \(-\epsilon\). In each prescribed
representation, both translated profiles of \(V_s w_N\) leave
every fixed bounded interval. More precisely, the translation
identities in Lemma~\ref{lem:initial} imply
\(\norm{\mathbf1_{[-M,M]}V_sw_N}_2\to0\) for each fixed \(M>0\).
Splitting the following integral into \([-M,M]\) and its complement
and applying Cauchy--Schwarz, we obtain
\[
 \int_{\R}|V_sv|\,|V_sw_N|\,dx\longrightarrow0:
\]
first choose \(M\) so that the \(L^2\) tail of the fixed vector
\(V_sv\) is small, then let \(N\to\infty\).

Set \(h_N=(v+w_N)/\sqrt2\). This is a unit vector orthogonal to
its reflection, and expansion of the squared moduli gives
\[
 \Delta_s(h_N)\le2\int_{\R}|V_sv|\,|V_sw_N|\,dx\longrightarrow0.
\]
By Theorem~\ref{prop:iterate}, there are \(h_N^*\in\mathcal E_S\)
with \(\norm{h_N^*-h_N}_2\to0\), since \(S\) is finite.
Both parity projections of \(h_N\) have norm \(1/\sqrt2\), so
both projections of \(h_N^*\) are nonzero for large \(N\). The
projection of \(h_N^*\) onto the parity subspace of \(v\) tends
to \(v/\sqrt2\). Normalizing the even and odd projections
separately yields \(e_0,o_0\), with vanishing real cross term in
every prescribed representation by the same argument as in the
proof of Theorem~\ref{thm:main}. The normalized component of parity
\(\epsilon\) converges to \(v\) as \(N\to\infty\), as required.
\end{proof}

The corollary concerns the two parity components separately; it
does not assert that both components may be prescribed at once.

\section{Consequences}\label{sec:consequences}

We first describe the same ambiguity in phase space and in the
Bargmann representation. We then use the theorem to settle the
cardinality question and the finite-time problem for free evolution.

\subsection{Weyl characteristics and Bargmann--Fock space}

Quadrature laws correspond to line restrictions of Weyl
characteristics, and a nonzero self-adjoint trace-zero rank-two
operator in the measurement kernel characterizes pure-state
nonuniqueness (see~\cite[Sections~2--3]{chst}). We record the
formulas to identify the operator supplied by our construction.
Write
\[
  (W(q,p)h)(x)=e^{iq(x+p/2)}h(x+p),\qquad (q,p)\in\R^2.
\]
For finite \(s\), the exact group identity
\[
 W(st,t)=C_s^*e^{itP}C_s=e^{itX_s}
\]
follows by applying both sides to \(h\): their common value at
\(x\) is \(e^{istx+ist^2/2}h(x+t)\).
The group \(t\mapsto W(t,0)\) is generated by \(Q\).
Thus the Fourier transform of a quadrature law is obtained by
restricting the Weyl characteristic of the state to a line through
the origin. For the orthogonal pair in \eqref{eq:pair}, we take the
difference of its rank-one projections:
\begin{equation}\label{eq:witness}
 T=\proj f-\proj g
   =|e_0\rangle\langle o_0|+|o_0\rangle\langle e_0| .
\end{equation}
Its nonzero eigenvalues are \(1\) and \(-1\), with eigenvectors
\(f\) and \(g\). The spectral theorem and Theorem~\ref{thm:main} give
\begin{equation}\label{eq:weyl}
 \Tr(TW(st,t))=0\quad(s\in S\cap\R,\ t\in\R),\qquad
 \Tr(TW(t,0))=0\quad(t\in\R)\quad\text{if }\infty\in S .
\end{equation}
Conversely, a nonzero self-adjoint trace-zero rank-two operator
satisfying \eqref{eq:weyl} has two opposite eigenvalues, and
uniqueness of the Fourier transforms of finite measures gives
equal measured laws for unit eigenvectors associated with its two
nonzero eigenvalues.

The Bargmann representation transfers this operator obstruction to
a Hilbert space of entire functions. The Bargmann transform
\[
 (\calB h)(z)=\pi^{-1/4}\int_{\R}
    e^{-x^2/2+\sqrt2\,xz-z^2/2}h(x)\,dx ,
\]
is unitary onto the space of entire functions with finite
norm for the measure \(\pi^{-1}e^{-|z|^2}\,dA(z)\) on \(\C\), where
\(dA\) denotes Lebesgue area measure~\cite{folland}.
Reflection is carried to \(F(z)\mapsto F(-z)\). The finite span
of Hermite functions is a core for the rotated quadratures (by
convergence of Hermite expansions of Schwartz functions in the
Schwartz topology). Its Bargmann image is the space of polynomials.
On this core,
\[
 \calB Q\calB^*=\frac{\partial_z+z}{\sqrt2},\qquad
 \calB P\calB^*=\frac{-i\partial_z+iz}{\sqrt2}.
\]
Thus the Fock quadrature associated with the angle \(\theta\) is
the self-adjoint closure of
\begin{equation}\label{eq:fock-quadrature}
 \frac{e^{-i\theta}\partial_z+e^{i\theta}z}{\sqrt2}.
\end{equation}
Unitarity carries the spectral laws to this representation. They
are not pointwise modulus measurements on complex lines; the lines
in \eqref{eq:weyl} lie in the real phase plane.

For completeness, substituting \(y=x+p\) in the Bargmann
integral gives the conjugated Weyl action
\begin{equation}\label{eq:fock-weyl}
 (\calB W(q,p)\calB^*F)(z)
 =e^{-|\alpha|^2/2-\overline\alpha z}F(z+\alpha),
 \qquad \alpha=(p+iq)/\sqrt2.
\end{equation}
Consequently the even and odd functions \(E=\calB e_0\) and
\(O=\calB o_0\) give the operator
\(\calB T\calB^*=|E\rangle\langle O|+|O\rangle\langle E|\).
Its characteristic under the conjugated Weyl representation
satisfies \eqref{eq:weyl}.

The same ambiguity can also be expressed through real spectral
multipliers. After changing the orthonormal basis of the span of
the two partners, one vector is a real measurable multiple of the
other in each of the prescribed spectral representations. The
multipliers may depend on the direction.

\begin{corollary}[Real spectral multipliers]\label{cor:realrange}
For every finite set \(S\) of quadrature directions there are
orthogonal unit Fock vectors \(F,H\) such that, writing
\(U_s=V_s\calB^*\), one has
\[
 U_sH=r_s\,U_sF\quad\text{a.e.},\qquad s\in S,
\]
for real measurable functions \(r_s\).
\end{corollary}

\begin{proof}
The empty family imposes no condition. Otherwise, let
\(F_+=\calB f\) and \(F_-=\calB g\) for the pair in
\eqref{eq:pair}. For \(\zeta\) on the unit circle set
\[
 F=\frac{F_++\zeta F_-}{\sqrt2},\qquad
 H=\frac{F_+-\zeta F_-}{i\sqrt2}.
\]
These vectors are orthonormal. Expanding the product and using
\(|U_s F_+|=|U_s F_-|\) gives
\(\operatorname{Im}(\overline{U_sF}\,U_sH)=0\) a.e.
The quotient is real wherever its denominator is nonzero. We must
also show that the numerator vanishes a.e. on the denominator's
zero set. On the set where \(U_sF_+\ne0\), each point rules
out at most one value of \(\zeta\) for which \(U_sF=0\). Fubini's theorem,
applied with the finite measure \(|U_sF_+|^2\,dx\) and normalized
Haar measure in \(\zeta\), shows that for almost every \(\zeta\)
the cancellation set is null for \(|U_sF_+|^2\,dx\). Since
the weight is positive there, the set is Lebesgue null.
Since there are only finitely many directions, we can choose one
\(\zeta\) outside the union of the exceptional sets of phases.
On the set \(\{U_sF_+=0\}\), both original spectral vectors
vanish a.e. by equality of their moduli.
Therefore \(U_sH=0\) a.e. on \(\{U_sF=0\}\), and the quotient
\(r_s=U_sH/U_sF\), extended by zero there, is real and has the
required property. The corresponding weighted integrability is
\[
 \int_{\R}|r_s(x)|^2|U_sF(x)|^2\,dx
 =\norm{U_sH}_2^2=1.
\]
The multipliers act on the indicated spectral vectors; we assert
no boundedness of the functions \(r_s\).
\end{proof}

\subsection{The least cardinality of a determining family}

Kiukas, Lahti, and Pellonp\"a\"a~\cite{klp} proved the sufficiency
of a dense family for determining arbitrary density operators.
In combination with Theorem~\ref{thm:main}, this gives an exact
answer to the cardinality question for pure states.

\begin{corollary}\label{cor:cardinal}
The least cardinality of a family of quadratures that determines
all pure states in \(L^2(\R)\) up to constant phase is
\(\aleph_0\).
\end{corollary}

\begin{proof}
Theorem~\ref{thm:main} excludes every finite family. For completeness,
we prove the known countable sufficiency for pure states directly. Take the countable set of rational slopes and
suppose two unit states \(f,g\) have equal laws there.
Then \(T=\proj f-\proj g\) satisfies \(\Tr(TW(st,t))=0\)
for all rational \(s\) and real \(t\).
The Weyl map is strongly continuous, so \(\Tr(TW(q,p))\)
is a continuous function of \((q,p)\). The union of the
rational-slope lines is dense in \(\R^2\). Therefore the
characteristic vanishes everywhere.

For each \(p\), this characteristic is the Fourier transform,
with positive sign, of the integrable function
\[
 x\longmapsto f(x+p/2)\overline{f(x-p/2)}
                -g(x+p/2)\overline{g(x-p/2)} .
\]
Fourier uniqueness gives equality of these products a.e.\ in \(x\)
for every \(p\). Applying Fubini and changing variables to
\(x+p/2,x-p/2\) shows that the two rank-one kernels agree a.e.
The projections are equal, and the states differ by a constant phase.
\end{proof}

\begin{remark}
Finiteness enters the construction at the choice of the initial
state, at the simultaneous estimates for the Fourier components
in the other representations, and in the number of corrections
per sweep. These bounds do not give uniform control as the family
grows to a dense set. Indeed, if a unit vector has even densities
in a dense family of quadratures, the preceding Weyl argument
implies \(|h\rangle\langle h|=|Rh\rangle\langle Rh|\), so
\(Rh=\pm h\).
\end{remark}

\subsection{Finite observations of the free Schr\"odinger evolution}

The connection between free evolution and fractional Fourier phase
retrieval was studied by Jaming~\cite{jaming,jaming-schrodinger}.
Theorem~\ref{thm:main} gives the following consequence.

\begin{corollary}\label{cor:schr}
Let \(t_1,\ldots,t_m\in\R\) be prescribed, and let
\(U(t)=e^{-itP^2/2}\). There are orthogonal unit initial states
\(f,g\in L^2(\R)\) such that
\[
 |U(t_j)f(x)|^2=|U(t_j)g(x)|^2
 \quad\text{for a.e. }x\in\R,\qquad 1\le j\le m.
\]
\end{corollary}

\begin{proof}
In Fourier variables, \(Q\) is \(i\partial_\xi\).
Conjugating it by the multiplier of \(U(t)\) gives
\(U(t)^*QU(t)=Q+tP\), first on the Schwartz class and then
as an identity of self-adjoint operators. Hence the position
law at time \(t\) is the initial law of \(Q+tP\).
Apply Theorem~\ref{thm:main} to this finite family.
\end{proof}

For comparison with Corollary~\ref{cor:schr}, Theorem~A of
Pineau, Ramos, and Taylor~\cite{prt} gives uniqueness up to constant
phase for mild \(C(I;L^2(\R))\) solutions observed throughout a
nonempty open time interval \(I\), with a common real potential in
\(L^1_tL^\infty_x+L^2_{t,x}\) locally on compact subintervals of
\(I\). Their free equation differs from ours by a rescaling of time.
Thus our result answers their finite-time question for the
one-dimensional free equation; it makes no claim about finite-time
nonuniqueness for nonzero potentials.

\subsection{Regularity of the partners}
The partners belong to \(L^2(\R)\), but the construction does not
control the oscillator energy
\(\norm{Qh}_2^2+\norm{Ph}_2^2\). In particular, the maximum,
measurable phase, square wave and large modulations used in a repair
come with no estimates propagating this energy through successive
repairs, even from a smooth compactly supported initial vector. Proposition~\ref{prop:finite-stage} controls norm
and density convergence, not derivatives or moments. Whether
orthogonal partners can always be chosen with finite oscillator
energy, or in the Schwartz class, remains open in this argument.

\appendix
\section{Quantitative parameter choices}\label{app:parameters}

We supplement the main proof with sufficient parameter choices for
Proposition~\ref{prop:repair} and Lemma~\ref{lem:initial}. The degree
of the Fourier approximation depends only on the tolerance; the
oscillation parameter also depends on the actual amplitude tails.
All norms on \(\mathbb T\) use normalized Haar measure.

\subsection{Errors in the finite Fourier sum}
We first bound the error in the density limit of Lemma~\ref{lem:fresnel}.
For \(A\in L^2(\R)\) and \(t\ne0\), set
\[
 \omega_t(A)=
 \left\|\bigl(e^{-i\xi^2/(2t)}-1\bigr)\calF A(\xi)\right\|_2 .
\]
This is the \(L^2\) error in the rescaled Fresnel identity
\eqref{eq:fresnel} after removal of the constant phase. By the density
estimate \eqref{eq:density},
\begin{equation}\label{app:fresnel-error}
 \left\|\abs{\calF C_tA}^2-\frac1{|t|}
                  \abs{A(\cdot/t)}^2\right\|_1
 \le2\norm A_2\,\omega_t(A).
\end{equation}
Moreover, for every \(M>0\),
\begin{equation}\label{app:frequency-tail}
 \omega_t(A)^2\le
 4\int_{|\xi|>M}|\calF A(\xi)|^2\,d\xi+
 \frac{M^4}{4t^2}\norm A_2^2 .
\end{equation}
Indeed, apply \(|e^{-iu}-1|\le\min\{2,|u|\}\) separately on
\(\{|\xi|>M\}\) and its complement. For fixed \(A\in L^2\),
we can first choose \(M\) to make the Fourier tail small and then
increase \(|t|\). In particular, \(\omega_t(A)\to0\).

To bound the error in \eqref{eq:split}, use the notation \(F,a,c,\phi_n\) of the proof of
Proposition~\ref{prop:repair}; thus
\(\norm F_2=1\), \(\norm a_2^2=c\le1\), and
\(\overline Fa\) is real. Let
\[
 p(\theta)=\sum_{\ell\in J}c_\ell e^{i\ell\theta},
 \qquad q_\ell=|c_\ell|,
\]
where \(J\subset\mathbb Z\setminus\{0\}\) is finite and symmetric,
\(p\) is real and even, and \(\norm p_\infty\le1\). For \(b\in\R\), put
\[
 B=\calF C_bF,\qquad
 M_{n,\ell}(\xi)=
       (\calF C_{\ell n}C_ba)(\xi-\ell n^2),\qquad
 G^p_{n,\tau}=F+ia\,p(\phi_n+\tau).
\]
We use the following error bounds:
\begin{align}
 e_\ell&=2\sqrt c\,\omega_{\ell n}(C_ba),&
 d_\ell&=\left(e_\ell+
       \int_{|x|\ge\sqrt n/|\ell|}|a(x)|^2\,dx\right)^{1/2},
       \label{app:packet-tails}\\
 d_0&=\left(\int_{|\xi|\ge n^{3/2}}|B(\xi)|^2\,d\xi\right)^{1/2}.
       \notag
\end{align}
Here \(e_\ell\) bounds the \(L^1\) profile error; \(d_\ell\) and
\(d_0\) bound the \(L^2\) tails of the mode and original vector.

\begin{proposition}\label{app:packet-bound}
For \(n>4\), uniformly in \(\tau\),
\[
 \left\|(I-R)\bigl(
       |\calF C_bG^p_{n,\tau}|^2-|B|^2\bigr)\right\|_1
 \le E_{b,p}(n),
\]
where
\begin{equation}\label{app:packet-residual}
 \begin{split}
 E_{b,p}(n)={}&2\sum_{\ell\in J}q_\ell^2e_\ell\\
 &+4\left(1+\sqrt c\sum_{\ell\in J}q_\ell\right)
       \left(d_0+\sum_{\ell\in J}q_\ell d_\ell\right).
 \end{split}
\end{equation}
For fixed \(F,a,b,p\), one has \(E_{b,p}(n)\to0\).
\end{proposition}

\begin{proof}
The profile
\[
 P_{n,\ell}(\xi)=\frac1{|\ell|n}
   \left|a\left(\frac{\xi-\ell n^2}{\ell n}\right)\right|^2
\]
satisfies
\(\norm{|M_{n,\ell}|^2-P_{n,\ell}}_1\le e_\ell\)
by \eqref{app:fresnel-error}. Changing variables in the profile outside
\(I_\ell=\{|\xi-\ell n^2|<n^{3/2}\}\) gives the integral in
\eqref{app:packet-tails}. Adding \(e_\ell\) bounds the squared norm
of \(M_{n,\ell}\) there by \(d_\ell^2\). The norm of \(B\) outside
\(I_0=\{|\xi|<n^{3/2}\}\) is \(d_0\). These intervals are disjoint
when \(n>4\).

For distinct components \(u_i,u_j\), with norms at most \(w_i,w_j\)
and \(L^2\) norms outside their respective disjoint intervals at
most \(z_i,z_j\), Cauchy--Schwarz gives
\(\norm{u_iu_j}_1\le w_i z_j+z_iw_j\).
For the components of \(\calF C_bG^p_{n,\tau}\), we can take
\[
 w_0=1,\quad z_0=d_0,\qquad
 w_\ell=q_\ell\sqrt c,\quad z_\ell=q_\ell d_\ell
 \quad(\ell\in J).
\]
The sum over unordered pairs is at most
\((\sum_{i\in\{0\}\cup J}w_i)
 (\sum_{i\in\{0\}\cup J}z_i)\).
The density expansion and the operator \(I-R\) each contribute
a factor \(2\). The diagonal profile errors contribute the first
term in \eqref{app:packet-residual}, since
\(\sum_{\ell\in J}q_\ell^2P_{n,\ell}\) is even.
The estimate is uniform in the offset, which contributes only
constant phases. For fixed \(F,a,b,p\), \(e_\ell\to0\) by
\eqref{app:frequency-tail}, and the tails in
\eqref{app:packet-tails} tend to zero.
\end{proof}

\subsection{The square-wave approximation}
It remains to choose the degree of the polynomial. The Fourier coefficients of \(\sigma(\theta)=\operatorname{sgn}(\cos\theta)\)
are
\[
 \widehat\sigma(0)=0,\qquad
 \widehat\sigma(\ell)=\frac{2}{\pi\ell}\sin(\pi\ell/2)
 \quad(\ell\ne0).
\]
Its degree-\(K\) Fej\'er mean \(p_K\) is real and even, has mean zero,
and satisfies \(\norm{p_K}_\infty\le1\). For \(K\ge1\), Parseval gives
\begin{align}
 \norm{\sigma-p_K}_2^2
 &=\sum_{0<|\ell|\le K}\frac{\ell^2}{(K+1)^2}
       |\widehat\sigma(\ell)|^2+
       \sum_{|\ell|>K}|\widehat\sigma(\ell)|^2\notag\\
 &\le\frac{8K}{\pi^2(K+1)^2}+\frac8{\pi^2K}
 \le\frac{16}{\pi^2K}.
 \label{app:fejer-degree}
\end{align}

As in the proof of Proposition~\ref{prop:repair}, for each fixed
\(n\), \eqref{eq:offset} gives an offset with
\[
 \norm{G_{n,\tau}-G^{p_K}_{n,\tau}}_2
 \le\sqrt{2c}\,\norm{\sigma-p_K}_2.
\]
By \eqref{eq:offset-density-error}, the difference of the
antisymmetric parts of their densities, in any of the representations,
has norm at most
\[
 4\sqrt{2c(1+c)}\,\norm{\sigma-p_K}_2
 \le8\norm{\sigma-p_K}_2.
\]
Allowing \(\varepsilon/2\) for this common-offset estimate and
\(\varepsilon/2\) for the finite Fourier sum, a sufficient choice
for the tolerance \(\varepsilon>0\) in Proposition~\ref{prop:repair} is
\[
 K>\left(\frac{64}{\pi\varepsilon}\right)^2,
 \qquad
 n>4,\qquad
 \max_b E_{b,p_K}(n)<\varepsilon/2.
\]
Here \(b\) runs over the parameters in Lemma~\ref{lem:change} for
the other directions, with no condition on the maximum if there are
none. Choose \(K\) from \(\varepsilon\), then \(n\) using
\eqref{app:frequency-tail} and \eqref{app:packet-tails}, and finally the
common offset. The normalized state uses the exact square wave.
Unlike \(K\), the sufficient choice of \(n\) depends on the actual
function tails; no uniform rate over the \(L^2\) unit sphere is asserted.

\subsection{An explicit initial state}
For the finite direction set \(S\) in Lemma~\ref{lem:initial}, choose
\(\beta\in\R\) with \(\beta+s\ne0\) for every \(s\in S\cap\R\), and put
\[
 u=\mathbf1_{[-1/2,1/2]},\qquad
 u_N(x)=e^{i\beta Nx}u(x-N),\qquad
 h_N=\frac{u_N+iRu_N}{\sqrt2}.
\]
For \(N>1\), the two position supports are disjoint, so \(h_N\) is
unit, \(\ip{h_N}{Rh_N}=0\), and \(\Delta_\infty(h_N)=0\).
Writing \(C(s)=2+|s|/4\), one has
\begin{equation}\label{app:seed-defect}
 \Delta_s(h_N)\le
 \frac{4C(s)}{\sqrt{\pi N|\beta+s|}}
 \qquad(s\in S\cap\R).
\end{equation}

Integration by parts gives, for \(\xi\ne0\),
\[
 |V_su(\xi)|\le\frac{C(s)}{\sqrt{2\pi}\,|\xi|}.
\]
The endpoint terms contribute at most \(2\), and
\(\int_{-1/2}^{1/2}|sx|\,dx=|s|/4\). Hence
\[
 T_s(L):=\int_{|\xi|\ge L}|V_su(\xi)|^2\,d\xi
 \le\frac{C(s)^2}{\pi L},\qquad L>0.
\]
The two spectral moduli are opposite translates of \(|V_su|\),
centered at \(\pm N(\beta+s)\). On each half-line one translate
lies in the tail of \(|V_su|\) beyond \(N|\beta+s|\). Thus splitting
the overlap at zero and applying Cauchy--Schwarz gives
\(\Delta_s(h_N)\le4\sqrt{T_s(N|\beta+s|)}\),
which proves \eqref{app:seed-defect}. Thus all defects are less than
\(\delta>0\) whenever
\begin{equation}\label{app:seed-parameter}
 N>\max\left\{1,\;
    \max_{s\in S\cap\R}
    \frac{16C(s)^2}{\pi\delta^2|\beta+s|}\right\},
\end{equation}
with the inner maximum omitted when \(S\cap\R\) is empty.
For Theorem~\ref{thm:main}, take \(\delta=(16m)^{-2}\) with
\(m=|S|\ge1\).

\section*{Statements and Declarations}
\noindent\textbf{Funding.} X. F. is supported by the National Science and Technology Council (No.~114-2115-M-A49-003-MY3). S. H. is supported by the National Natural Science Foundation of China (No.~12371133).

\medskip
\noindent\textbf{Data availability.} No research datasets are required
for the results of this theoretical study.

\medskip
\noindent\textbf{Statement on generative AI.}
ChatGPT (OpenAI) was used to assist with the development and checking
of mathematical arguments, including the formulation and proof of
Corollary~\ref{cor:parity-density} and the checking of the repair and
iteration estimates in Sections~\ref{sec:repair}--\ref{sec:iteration},
as well as reference verification and drafting and editing of the
manuscript.

\end{document}